\documentclass[11pt]{article}

\usepackage[a4paper,margin=1in]{geometry}
\usepackage{amsmath,amssymb,amsthm}
\usepackage[
colorlinks=false,
linkbordercolor={1 0 0},
citebordercolor={0 1 0},
urlbordercolor={0 1 1}
]{hyperref}
\allowdisplaybreaks
\numberwithin{equation}{section}

\newtheorem{theorem}{Theorem}[section]
\newtheorem{lemma}[theorem]{Lemma}

\newtheorem{corollary}[theorem]{Corollary}
\theoremstyle{definition}
\newtheorem{definition}[theorem]{Definition}
\newtheorem{example}[theorem]{Example}
\theoremstyle{definition}
\newtheorem{remark}[theorem]{Remark}

\newcommand{\Mcal}{\mathcal M}

\newcommand{\mex}{\operatorname{mex}}
\newcommand{\Tot}{\operatorname{tot}}

\title{\bf Second \(r\)-Gaps and Gap Sequences in Partitions and Overpartitions}
\title{\bf Second $r$-Gaps and Gap Sequences in Partitions and Overpartitions}

\author{
	Yong-Chao Shen\\
	School of Mathematics and KL-AAGDM, Tianjin University\\
	Tianjin 300350, China\\
	\texttt{yc\_s@tju.edu.cn}
}

\date{}

\begin{document}
	
	\maketitle
	
	\begin{abstract}
		Recently, the second minimal excludant and mex sequences of ordinary
		partitions and overpartitions have been extensively studied from both
		analytic and combinatorial perspectives.
		In this paper, we extend these investigations to $r$-gaps, defined
		as positive integers whose multiplicities are less than $r$.
		We study the second smallest $r$-gap and consecutive $r$-gap sequences
		for ordinary partitions and overpartitions, establish several identities,
		and provide both analytic and combinatorial proofs.
	\end{abstract}
	

	\section{Introduction}
	
An integer partition of a nonnegative integer $n$ is a
weakly decreasing finite sequence
$\lambda=(\lambda_1,\ldots,\lambda_\ell)$ of positive
integers such that
$\lambda_1+\cdots+\lambda_\ell=n$,
with the empty partition allowed when $n=0$.
We also write
$\lambda=(1^{f_1(\lambda)}2^{f_2(\lambda)}\cdots)$,
where $f_j(\lambda)$ denotes the multiplicity of
the part $j$ in $\lambda$.
The minimal excludant, or mex, of $\lambda$ is the
least positive integer that does not occur as a part,
namely,
\[
\operatorname{mex}(\lambda)
=\min\{j\ge1:f_j(\lambda)=0\}.
\]
Grabner and Knopfmacher \cite{9} studied this statistic under the name "smallest gap" and obtained generating functions and asymptotic estimates for its average over partitions. Andrews and Newman \cite{1} subsequently investigated this statistic as the minimal excludant and established further partition identities. Since then, mex-related partition identities have
attracted considerable attention from both analytic
and combinatorial perspectives.
For example, Hopkins, Sellers, and Stanton
\cite{14}
investigated connections between the mex and
Dyson's crank; Kang, Li, and Wang
\cite{15} refined partition identities
relating the parity of the mex to Frobenius
symbols; and Dhar, Mukhopadhyay, and Sarma
\cite{16}
established further identities connecting
extended mex functions with the rank and crank
of partitions.
	
	A natural multiplicity generalization of the mex is the \emph{least
		$r$-gap}. Ballantine and Merca \cite{3} studied the
	statistic
	\[
	g_r(\lambda)=\min\{j\ge 1:f_j(\lambda)<r\},
	\]
	where $r$ is a positive integer. In particular,
	$g_1(\lambda)=\mex(\lambda)$. Thus, the least $r$-gap generalizes the mex by replacing
	the condition that a part does not occur with the condition
	that it occurs fewer than $r$ times.
	
	A complementary direction is to consider successive missing parts.
	Kaur, Rana, and Eyyunni \cite{11} studied the second minimal
	excludant, the difference between the first two missing parts, and
	\emph{mex sequences}, which consist of consecutive missing positive
	integers beginning with the mex. If $p_m^{\rm mex}(n)$ denotes the number
	of partitions of $n$ whose mex sequence has length at least $m$, they
	obtained the generating function
	\[
	\sum_{n\ge0}p_m^{\rm mex}(n)q^n
	=\frac{1}{(q;q^2)_\infty(q^{m+1};q^2)_\infty}.
	\]
	Their results yield different partition-theoretic interpretations
	according to the parity of $m$. Hopkins and Sellers
	\cite{10} subsequently provided bijective proofs of these
	mex-sequence identities.

Motivated by these developments, we investigate the second \(r\)-gap and consecutive \(r\)-gap sequences in ordinary partitions. We derive generating functions for the sum of the second \(r\)-gaps and for prescribed differences between the first two \(r\)-gaps, together with direct bijections for certain special cases. We also study \(r\)-gap sequences of length at least \(m\) and exactly \(m\), obtaining combinatorial interpretations in terms of restricted parts, staircase partitions, and largest repeated \(r\)-multiples. Our main approach is based on a decomposition of part multiplicities that relates \(r\)-gaps to ordinary missing parts.
	
	Related problems have also been investigated for overpartitions. Aricheta and Donato \cite{2} studied minimal excludants and least \(r\)-gaps based on the multiplicities of non-overlined parts. Donato \cite{6} considered further definitions of overpartition minimal excludants, while Chen, Chen, He, Huang, and Zhang \cite{4} investigated second minimal excludants and mex sequences defined by missing part sizes. Here we adopt a total-multiplicity convention, counting both overlined and non-overlined occurrences of each part size, and extend the corresponding gap statistics to the threshold \(r\). We obtain generating functions and combinatorial interpretations for the second \(r\)-gap, prescribed differences, and consecutive \(r\)-gap sequences of length at least \(m\) and exactly \(m\). The resulting bijections use staircase partitions, with binary choices recording overlining, and conjugation of quotient partitions.
	
	Throughout, we use the standard $q$-Pochhammer notation
	\[
	(a;q)_n=\prod_{j=0}^{n-1}(1-aq^j),
	\qquad
	(a;q)_\infty=\prod_{j\ge0}(1-aq^j),
	\]
	and write
	\[
	T_k=\frac{k(k+1)}2,\qquad
	\Delta_k=(k,k-1,\ldots,2,1).
	\]
	
	The paper is organized as follows. Section \ref{2} introduces the basic multiplicity
	decomposition and recalls the bijections
	used throughout the paper. In Section~\ref{3}, we study the second
	$r$-gap of ordinary partitions, its sum over partitions of a fixed
	integer, and prescribed differences between the first two $r$-gaps,
	including bijections for certain special cases. Section~\ref{4} treats
	consecutive $r$-gap sequences and gives interpretations for sequences
	of length at least $m$ and of length exactly $m$. Section~\ref{5} develops
	the corresponding theory for overpartitions under the total-multiplicity
	convention.

	\section{Preliminaries and bijective tools}
	\label{2}

	\begin{lemma} \label{lem:decomposition}
		For \(r\ge1\), every partition \(\lambda\) determines a unique pair
		\((\rho,\nu)\) by
		\[
		f_j(\lambda)=r f_j(\nu)+f_j(\rho),
		\qquad
		0\le f_j(\rho)<r.
		\]
		Moreover,
		\[
		|\lambda|=|\rho|+r|\nu|
		\]
		and
		\[
		f_j(\lambda)<r
		\iff
		j\notin\nu.
		\]
		Hence the \(k\)-th \(r\)-gap of \(\lambda\) is the \(k\)-th missing positive
		integer of \(\nu\).
	\end{lemma}
	
	\begin{proof}
		Write
		\[
		f_j(\lambda)=r a_j+b_j,\qquad 0\le b_j<r,
		\]
		and let
		\[
		\nu=(1^{a_1}2^{a_2}\cdots),
		\qquad
		\rho=(1^{b_1}2^{b_2}\cdots).
		\]
		The result follows immediately from the above decomposition.
	\end{proof}
	
	The generating function for partitions in which each part occurs fewer than \(r\) times is
	\begin{equation}\label{eq:remainderGF}
		\sum_{\rho:\,f_j(\rho)<r}q^{|\rho|}
		=
		\prod_{j\ge1}\frac{1-q^{rj}}{1-q^j}
		=
		\frac{(q^r;q^r)_\infty}{(q;q)_\infty}.
	\end{equation}

	We recall in this section two bijections that will
	play key roles in our proofs of the main theorems.
	
\textbf{Glaisher's bijection}:
		For \(r\ge2\), there is a weight-preserving bijection
		\[
		G_r:
		\{\rho:f_j(\rho)<r\text{ for all }j\}
		\longrightarrow
		\{\xi:\text{no part of }\xi\text{ is divisible by }r\}.
		\]
	
	\begin{proof}
		Starting with \(\rho\), replace \(rj\) by \(r\) copies
		of \(j\):
		\[
		rj\longmapsto j^r.
		\]
		The process terminates with a partition \(\xi\) having no part divisible by
		\(r\).
		
		The inverse repeatedly merges $r$ equal parts $j$ into
		a single part $rj$. Uniqueness follows from the base-$r$
		expansion of multiplicities.
	\end{proof}
	For $r=1$, we let $G_1(\emptyset)=\emptyset$.

	Let \(\Mcal_m\) be the set of partitions whose ordinary mex sequence has
	length at least \(m\).
	
\textbf{The Hopkins--Sellers mex-sequence bijection}:
		There is a weight-preserving bijection
		\[
		\Psi_m:\Mcal_m
		\longrightarrow
		\left\{(\delta,\eta):
		\begin{array}{l}
			\delta\text{ is a strict partition},\\
			\text{all parts of }\eta\text{ are }>m,\\
			\eta_i\equiv m+1\pmod2
		\end{array}
		\right\}.
		\]
	
	\begin{proof}
		Let \(s=\mex(\kappa)\).  If the mex sequence is infinite, \(\kappa\) has
		no gaps and \(\kappa'\) is strict; let
		\[
		\Psi_m(\kappa)=(\kappa',\varnothing).
		\]
		
		Otherwise split \(\kappa\) at the mex gap as
		\[
		\kappa=(\kappa_1,\ldots,\kappa_i,
		\sigma_{i+1},\ldots,\sigma_j),
		\]
		where \(\sigma_{i+1}=s-1\) and
		\(\kappa_i\ge s+m\).  Starting with $\sigma_{i+1}=s-1$, define
		\(\sigma_i,\ldots,\sigma_1\) recursively by choosing
		\[
		\sigma_\ell\in\{\sigma_{\ell+1},\sigma_{\ell+1}+1\}
		\]
		so that
		\[
		\kappa_\ell-\sigma_\ell\equiv m+1\pmod2.
		\]
		The resulting partition
		\[
		\sigma=(\sigma_1,\ldots,\sigma_j)
		\]
		has no gaps, hence \(\delta=\sigma'\) is strict.  Let
		\[
		\eta=(\kappa_1-\sigma_1,\ldots,\kappa_i-\sigma_i).
		\]
		Then every part of \(\eta\) is greater than \(m\) and congruent to \(m+1\pmod2\).
		
		Conversely, given \((\delta,\eta)\), pad \(\eta\) with zeros and let
		\[
		\kappa=\delta'\oplus\eta,
		\]
		where \(\oplus\) denotes componentwise addition.  This is the inverse map;
		see \cite{10} for the verification.
	\end{proof}

	We also require the classical combinatorial form of Gauss's identity
	\[
	(-q;q)_\infty
	=
	\frac{1}{(q^2;q^2)_\infty}
	\sum_{k\ge0}q^{T_k}.
	\]

Motivated by the proof of Theorem~5.2 of Li, Seo, Stanton, and Yee
\cite{13},
we give explicitly the generalized Durfee rectangle bijection suggested
there; see also \cite[Section~7]{13}.

\begin{lemma} \label{lem:2.4}
	Let $\mathcal D$ be the set of partitions into distinct parts and
	$\mathcal E$ the set of partitions into even parts.  For
	\[
	\Delta_j=(j,j-1,\ldots,1),\qquad \Delta_0=\varnothing,
	\]
	there is a weight-preserving bijection $\Gamma$
	\[
	\mathcal D
	\longleftrightarrow
	\bigsqcup_{j\ge0}\bigl(\mathcal E\times\{\Delta_j\}\bigr).
	\]
\end{lemma}

\begin{proof}
	Let $
	\lambda=(\lambda_1>\cdots>\lambda_\ell>0)$
	and  $
	\gamma_i=\lambda_i-(\ell-i+1), (1\le i\le\ell).$
	Thus
	\[
	\gamma_1\ge\cdots\ge\gamma_\ell\ge0.
	\]
	We regard \(\gamma\) as a weakly decreasing sequence of nonnegative integers, with zeros counted as even parts.  Separate the parts of \(\gamma\) according to parity, and write them as
	\[
	2a_1\ge\cdots\ge2a_e\ge0,
	\qquad
	2b_1+1\ge\cdots\ge2b_o+1>0.
	\]
	
	If $e\ge o$, let $ s=o, j=e-o,
	 w=s+j+1$,  and define $
	\chi=(w+b_1,\ldots,w+b_o,a'),$
	where \(a'\) denotes the conjugate partition of \(a=(a_1,\ldots,a_e)\).
	
	If $e<o$, let $ s=e, j=o-e-1,
	 w=s+j+1,$ and define $
	\chi=(w+a_1,\ldots,w+a_e,w,b'),$
	where \(b'\) denotes the conjugate partition of \(b=(b_1,\ldots,b_o)\).
	
	In either case let
	\[
	\Gamma(\lambda)=(2\chi,\Delta_j).
	\]
	
	The construction is reversible. Given \((2\chi,\Delta_j)\), let
	\[
	s=\max\bigl(\{t\ge1:\chi_t\ge t+j+1\}\cup\{0\}\bigr).
	\]
	Then \(\chi_{s+1}\le s+j+1\), and the two cases are distinguished by whether
	\[
	\chi_{s+1}<s+j+1
	\quad\text{or}\quad
	\chi_{s+1}=s+j+1.
	\]

The inverse construction uniquely recovers
$a$ and $b$, and hence $\gamma$ and $\lambda$.

Finally, the identities
\[
T_{2s+j}+s=T_j+2s(s+j+1)
\quad\text{and}\quad
T_{2s+j+1}+s+j+1=T_j+2(s+1)(s+j+1)
\]
show that
\[
|\lambda|=|\Delta_j|+|2\chi|.
\]
Hence the bijection is weight-preserving.
\end{proof}
	
	\begin{remark}
		Vandervelde \cite{12} proved the corresponding identity and
		constructed a bijection in the balanced case.  Fu and Tang
		\cite{7} subsequently extended this approach to strict partitions
		of arbitrary BG-rank.
	\end{remark}

	\begin{remark}
		The three maps in this section are classical tools and they will
		play key roles in our proofs of the main theorems.
	\end{remark}
	
	\section{The first and second \(r\)-gaps of ordinary partitions}
	\label{3}
	
\begin{definition}
	Let \(\lambda\) be a partition and \(r\ge1\). A positive integer \(j\) is an \(r\)-gap of \(\lambda\) if $
	f_j(\lambda)<r.$
	Denote the \(r\)-gaps in increasing order by $
	g_{r,1}(\lambda)<g_{r,2}(\lambda)<\cdots.$
\end{definition}

	In this section, we study the first two $r$-gaps of ordinary
	partitions. We derive generating functions for the sum of
	the second $r$-gaps and the difference between the sums
	of the first and second $r$-gaps. We then consider partitions
	satisfying $
	g_{r,2}(\lambda)-g_{r,1}(\lambda)=t,$
	where $t$ is a fixed positive integer, and provide
	corresponding combinatorial interpretations.

	\subsection{Sums of the first two $r$-gaps}

	Before studying the second $r$-gap, we recall
	the following identity of Ballantine and Merca
	\cite[Theorem~1.1]{3}:
	\[
	\sum_{n\ge0}\sigma_{1,r}(n)q^n
	=\frac{1}{(q;q)_\infty}
	\sum_{k\ge0}q^{rT_k}
	=\frac{(q^{2r};q^{2r})_\infty}
	{(q;q)_\infty(q^r;q^{2r})_\infty},
	\]
	where
	\[
	\sigma_{1,r}(n)
	=\sum_{\lambda\vdash n}g_{r,1}(\lambda).
	\]
	We now consider the corresponding sum
	of the second $r$-gaps.

Let
	\[
	\sigma_{2,r}(n)
	=
	\sum_{\lambda\vdash n}g_{r,2}(\lambda).
	\]
	For \(r=1\), this is the second-mex sum
	\(\sigma_2\operatorname{mex}(n)\).
	
	\begin{theorem}
		For every \(r\ge1\),
		\begin{equation}\label{eq:second-gap-sum}
			{
				\sum_{n\ge0}\sigma_{2,r}(n)q^n
				=
				\frac{1}{(q;q)_\infty}
				\sum_{k\ge2}
				k(1-q^{rk})
				\sum_{s=1}^{k-1}
				q^{r(T_{k-1}-s)}(1-q^{rs}).
			}
		\end{equation}
		Equivalently,
		\begin{align}
			\sum_{n\ge0}\sigma_{2,r}(n)q^n
			=
			\frac{1}{(q;q)_\infty}
			\sum_{k\ge2}
			k(1-q^{rk})
			\left(
			q^{rT_{k-2}}
			\frac{1-q^{r(k-1)}}{1-q^r}
			-
			(k-1)q^{rT_{k-1}}
			\right).
			\label{eq:second-gap-sum-2}
		\end{align}
	\end{theorem}
	
	\begin{proof}
		Suppose
		\[
		g_{r,1}(\lambda)=s,\qquad
		g_{r,2}(\lambda)=k,
		\qquad 1\le s<k.
		\]
		Then all positive integers less than \(k\), except \(s\), occur at least
		\(r\) times, while
		\[
		f_s(\lambda)<r,\qquad f_k(\lambda)<r.
		\]
		Thus the generating function for partitions with these fixed first and
		second \(r\)-gaps is
		\[
		\left(
		\prod_{\substack{1\le j<k\\j\ne s}}
		\frac{q^{rj}}{1-q^j}
		\right)
		\frac{1-q^{rs}}{1-q^s}
		\frac{1-q^{rk}}{1-q^k}
		\prod_{j\ge k+1}\frac{1}{1-q^j}.
		\]
		The forced parts contribute
		\[
		r\left(1+2+\cdots+(k-1)-s\right)
		=
		r(T_{k-1}-s),
		\]
		and therefore the preceding product becomes
		\[
		\frac{
			q^{r(T_{k-1}-s)}
			(1-q^{rs})(1-q^{rk})
		}{
			(q;q)_\infty
		}.
		\]
		Since every such partition contributes its second \(r\)-gap \(k\) to
		\(\sigma_{2,r}(n)\), we multiply by \(k\), sum over
		\[
		s=1,\ldots,k-1,
		\]
		and then sum over \(k\ge2\).  This gives
		\eqref{eq:second-gap-sum}.
		
		For the second form, observe that
		\[
		\begin{aligned}
			\sum_{s=1}^{k-1}
			q^{r(T_{k-1}-s)}(1-q^{rs})
			&=
			\sum_{s=1}^{k-1}q^{r(T_{k-1}-s)}
			-
			(k-1)q^{rT_{k-1}}\\
			&=
			q^{rT_{k-2}}
			\frac{1-q^{r(k-1)}}{1-q^r}
			-
			(k-1)q^{rT_{k-1}}.
		\end{aligned}
		\]
		Substitution proves \eqref{eq:second-gap-sum-2}.
	\end{proof}

	We next consider the difference between the sums of the first and second $r$-gaps and provide a combinatorial interpretation.
	
	\begin{theorem}
		For $r\ge1$, let $
		D_r(n)=\sigma_{2,r}(n)-\sigma_{1,r}(n).$
		Then
		\[
		\sum_{n\ge0}D_r(n)q^n
		=\frac{1}{(q;q)_\infty}
		\left(
		\frac{1}{1-q^r}
		-\sum_{k\ge1}kq^{rT_k}
		\right).
		\]
		Moreover, $D_r(n)$ counts triples $(\alpha,k,s)$
		such that
		\[
		1\le s\le k,\qquad
		rs\notin\alpha,\qquad
		|\alpha|+r(T_k-s)=n.
		\]
		Equivalently, it counts pairs consisting of a
		partition $\alpha$ and an $r$-staircase
		$r(\Delta_k\setminus\{s\})$, where the missing
		part $rs$ is specified and does not occur in
		$\alpha$.
	\end{theorem}
	
	\begin{proof}[Analytic proof]
		For each partition $\lambda$, we have
		\[
		g_{r,2}(\lambda)-g_{r,1}(\lambda)
		=\#\{k:g_{r,1}(\lambda)\le k<g_{r,2}(\lambda)\}.
		\]
		Fix such a $k$ and let $s=g_{r,1}(\lambda)$.
		Then $1,\ldots,k$, except $s$, occur at least
		$r$ times, while $s$ occurs fewer than $r$ times.
		Consequently,
		\[
		\begin{aligned}
			\sum_{n\ge0}D_r(n)q^n
			&=\frac{1}{(q;q)_\infty}
			\sum_{k\ge1}\sum_{s=1}^k
			q^{r(T_k-s)}(1-q^{rs})\\
			&=\frac{1}{(q;q)_\infty}
			\sum_{k\ge1}
			\left(
			\frac{q^{rT_{k-1}}-q^{rT_k}}{1-q^r}
			-kq^{rT_k}
			\right)\\
			&=\frac{1}{(q;q)_\infty}
			\left(
			\frac{1}{1-q^r}
			-\sum_{k\ge1}kq^{rT_k}
			\right).
		\end{aligned}
		\]
	\end{proof}
	
	\begin{proof}[Combinatorial  proof]
		Consider pairs $(\lambda,k)$ with $
		\lambda\vdash n,
		g_{r,1}(\lambda)\le k<g_{r,2}(\lambda).$
		They are counted by $D_r(n)$. Let
		$s=g_{r,1}(\lambda)$ and, by Lemma~\ref{lem:decomposition},
		write $\lambda\leftrightarrow(\rho,\nu)$.
		Then $s\notin\nu$, while every other part
		$1,\ldots,k$ occurs in $\nu$.
		
		Remove one copy of each part
		$1,\ldots,k$, except $s$ from $\nu$,
		forming $\Delta_k\setminus\{s\}$.
		Let $\pi$ be the remaining partition and let
		\[
		\alpha=G_r(\rho)\cup r\pi.
		\]
		Since $s\notin\pi$ and $G_r(\rho)$ contains
		no multiple of $r$, we have $rs\notin\alpha$.
		Moreover,
		\[
		|\alpha|+r(T_k-s)=|\lambda|=n.
		\]
		
		Conversely, given $(\alpha,k,s)$ satisfying
		the stated conditions, separate the parts
		of $\alpha$ divisible by $r$ from those not
		divisible by $r$, obtaining $
		\alpha=\xi\cup r\pi.$
		Recover $\rho=G_r^{-1}(\xi)$ and let
		\[
		\nu=\pi\cup(\Delta_k\setminus\{s\}).
		\]
		The decomposition in Lemma~\ref{lem:decomposition} then
		uniquely recovers $\lambda$, with $
		g_{r,1}(\lambda)=s,
		g_{r,2}(\lambda)>k.$
		Thus the construction is a weight-preserving
		bijection.
	\end{proof}
	
	\begin{corollary}
		For $r\ge1$ and $n\ge0$,
		\[
		D_r(n)=
		\sum_{j\ge0}p(n-rj)
		-\sum_{k\ge1}k\,p(n-rT_k),
		\]
		where $p(n)=0$ for $n<0$.
	\end{corollary}
	
	\subsection{Partitions with a fixed difference between the first two \(r\)-gaps}
	
	For \(t\ge1\), let
	\[
	\Delta_{r,t}(n)
	=
	\#\{\lambda\vdash n:
	g_{r,2}(\lambda)-g_{r,1}(\lambda)=t\}.
	\]
	For \(r=1\), this reduces to the function \(\Delta_t(n)\) studied in the
	ordinary second-mex setting.
	
	\begin{theorem} \label{thm:3.4}
		For every \(r,t\ge1\),
		\begin{equation}\label{eq:fixed-difference}
			{
				\sum_{n\ge0}\Delta_{r,t}(n)q^n
				=
				\frac{1}{(q;q)_\infty}
				\sum_{s\ge1}
				q^{r(T_{s+t-1}-s)}
				(1-q^{rs})(1-q^{r(s+t)}).
			}
		\end{equation}
	\end{theorem}
	
	\begin{proof}
		
		Suppose that
		\[
		g_{r,1}(\lambda)=s,\qquad
		g_{r,2}(\lambda)=s+t.
		\]
		Then
		\[
		\begin{cases}
			f_j(\lambda)\ge r,
			& 1\le j<s \text{ or } s<j<s+t,\\[2pt]
			f_j(\lambda)<r,
			& j=s \text{ or } j=s+t.
		\end{cases}
		\]
		There is no restriction on parts greater than \(s+t\).
		
		Hence the generating function for partitions with these fixed two
		\(r\)-gaps is
		\[
		\left(
		\prod_{j=1}^{s-1}\frac{q^{rj}}{1-q^j}
		\right)
		\frac{1-q^{rs}}{1-q^s}
		\left(
		\prod_{j=s+1}^{s+t-1}\frac{q^{rj}}{1-q^j}
		\right)
		\frac{1-q^{r(s+t)}}{1-q^{s+t}}
		\prod_{j\ge s+t+1}\frac{1}{1-q^j}.
		\]
		The forced parts have total weight
		\[
		r\left(
		1+\cdots+(s-1)+(s+1)+\cdots+(s+t-1)
		\right)
		=
		r(T_{s+t-1}-s).
		\]
	
	Simplifying the product yields
	
		\[
		\frac{
			q^{r(T_{s+t-1}-s)}
			(1-q^{rs})(1-q^{r(s+t)})
		}{
			(q;q)_\infty
		}.
		\]
		Finally, sum over all \(s\ge1\).
	\end{proof}

	For \(s,t\ge1\), let $
	K_{s,t}
	=
	(s+t-1,s+t-2,\ldots,s+1,s-1,\ldots,2,1).$
	Thus
	\[
	K_{s,t}=\Delta_{s+t-1}\setminus\{s\}
	,  |K_{s,t}|=T_{s+t-1}-s.
	\]
	
	\begin{theorem} \label{thm:3.5}
		For every \(t\ge1\), there is a weight-preserving bijection $\phi_1$
		\[
		{
			\{\lambda:g_{r,2}(\lambda)-g_{r,1}(\lambda)=t\}
			\longleftrightarrow
			\bigcup_{s\ge1}
			\{(\alpha,rK_{s,t}):rs,r(s+t)\notin\alpha\}.
		}
		\]
	\end{theorem}
	
	\begin{proof}
		Let
		$g_{r,1}(\lambda)=s,
		g_{r,2}(\lambda)=s+t$,
		and using Lemma~\ref{lem:decomposition}, write
		$\lambda\longleftrightarrow(\rho,\nu)$. Then $1,\ldots,s-1$ occur in \(\nu\), $s$ does not occur, $s+1,\ldots,s+t-1$
		occur, and $	s+t$ does not occur.
		
		Remove one copy of each of the parts $
		1,\ldots,s-1,s+1,\ldots,s+t-1$ from $\nu$.  The removed parts form $
		K_{s,t}
		=
		\Delta_{s+t-1}\setminus\{s\}.$
		Let the remaining partition be \(\pi\), then $
		s,s+t\notin\pi.$
		
		Apply the generalized Glaisher bijection to \(\rho\): $\xi=G_r(\rho)$,
	and let
		\[
		\alpha=\xi\cup r\pi,
		\qquad
		\beta=rK_{s,t}.
		\]
		Since no part of \(\xi\) is divisible by \(r\), we have $
		rs,r(s+t)\notin\alpha.$
		Moreover,
		\[
		|\alpha|+|\beta|
		=
		|\rho|+r|\pi|+r|K_{s,t}|
		=
		|\lambda|.
		\]
		
		It is clear that the construction is reversible.
	\end{proof}
	
	\subsection{The special case \(t=1\)}
	
	For \(t=1\),
	\begin{equation}\label{eq:t1}
		{
			\sum_{n\ge0}\Delta_{r,1}(n)q^n
			=
			\frac{1-q^r}{(q;q)_\infty}
			\sum_{k\ge0}q^{rT_k}.
		}
	\end{equation}
	Thus \(\Delta_{r,1}(n)\) counts pairs
	\[
	(\alpha,r\Delta_k),
	\qquad
	r\notin\alpha,\quad k\ge0.
	\]
	
	\begin{theorem}
		There is a weight-preserving bijection $\phi_2$
		\[
		\{\lambda:g_{r,2}(\lambda)=g_{r,1}(\lambda)+1\}
		\longleftrightarrow
		\{(\alpha,r\Delta_k):r\notin\alpha,\ k\ge0\}.
		\]
	\end{theorem}
	
	\begin{proof}
		Let $
		g_{r,1}(\lambda)=s+1,
		g_{r,2}(\lambda)=s+2,$
		where \(s\ge0\). 
		Remove $r$ copies of each part $1,\ldots,s$,
		and merge the $r$ copies of each $j$ into a
		single part $rj$, forming the staircase $r\Delta_s$.
		 Let \(\mu\) be the remaining
		partition and let \(k=s\).
		
		\smallskip\noindent
		
	Case 1: If $r\notin\mu$, let $(\alpha,r\Delta_k)=(\mu,r\Delta_s)$.

		Case 2: If $r\in\mu$, repeat the following procedure
		until no part $r$ remains. First remove one part $r$
		from $\mu$.
		
		If $k>0$ and at least $r$ copies of $k$ remain in
		$\mu$, perform
		\[
		r+k^r\longmapsto(k+1)^r,
		\]
		leaving $k$ unchanged.
		
		If $k>0$ and fewer than $r$ copies of $k$ remain,
		use the largest staircase part to perform
		\[
		r+rk\longmapsto(k+1)^r,\qquad
		r\Delta_k\longmapsto r\Delta_{k-1}.
		\]
		
		If $k=0$, replace the removed part $r$ by $r$
		copies of $1$.
		
		When $r=1$, the last case cannot occur: if $k$
		decreases from $1$ to $0$, the last remaining
		part $1$ has already been used, while if $k=0$
		initially, the part $1$ does not occur.
		

For the inverse, start with \(\mu=\alpha\). If \(k>0\), repeatedly replace
\[
(k+1)^r\longmapsto r+k^r
\]
until fewer than \(r\) copies of \(k+1\) remain. If \(k=0\) and \(r>1\), instead repeatedly replace \(1^r\) by \(r\). Next, if at least \(r\) copies of \(k+2\) remain, replace
\[
(k+2)^r\longmapsto r,
\qquad
r\Delta_k\longmapsto r\Delta_{k+1},
\]
and repeat the procedure at height \(k+1\). Otherwise, stop. Finally, replacing each staircase part \(rj\) by \(r\) copies of \(j\) and adjoining them to \(\mu\) recovers \(\lambda\). Thus the construction is reversible.
	\end{proof}
	\begin{example}
	Let $\lambda=(5,4,3,2^3,1^3), r=2$. Then $s=k=2, g_{r,1}(\lambda)=3, g_{r,2}(\lambda)=4,$ $\mu=(5,4,3,2,1), \Delta_2=(2,1)$. After removing one part \(r=2\), fewer than \(r\)=2 copies of \(k=2\) remain in \(\mu\), therefore
	\[
	2+2*2\longmapsto3^2,\qquad
	2\Delta_2\longmapsto 2\Delta_{1}.
	\]
	So $\alpha=(5,4,3^3,1), r\Delta_1=(2)$.
	\end{example}

	\subsection{The special case \(t=2\)}
	
	For \(t=2\), Theorem \ref{thm:3.4} gives
	\begin{equation}\label{eq:t2-directsum}
		\sum_{n\ge0}\Delta_{r,2}(n)q^n
		=
		\frac{1}{(q;q)_\infty}
		\sum_{s\ge1}q^{r(T_s+1)}
		(1-q^{rs})(1-q^{r(s+2)}).
	\end{equation}
With $Q=q^r$, we have
\[
Q^{T_s+1}(1-Q^s)(1-Q^{s+2})
=
Q^{T_s+1}-Q^{T_{s+1}}
-Q^{T_{s+1}+2}+Q^{T_{s+2}}.
\]
Hence, 
\[
\begin{aligned}
	\sum_{s\ge1}Q^{T_s+1}(1-Q^s)(1-Q^{s+2})
	&=
	Q\sum_{k\ge1}Q^{T_k}
	-\sum_{k\ge2}Q^{T_k}\\
	&\quad
	-Q^2\sum_{k\ge2}Q^{T_k}
	+\sum_{k\ge3}Q^{T_k}\\
	&=
	Q(1-Q)\sum_{k\ge1}Q^{T_k}.
\end{aligned}
\]
Therefore,
\[
\sum_{n\ge0}\Delta_{r,2}(n)q^n
=
\frac{q^r(1-q^r)}{(q;q)_\infty}
\sum_{k\ge1}q^{rT_k}.
\]
	We now give a direct bijection for the compact interpretation on the
	right-hand side.
	
	\begin{theorem}
		For every \(r\ge1\), there is a weight-preserving bijection $\phi_3$
		\[
		{
			\{\lambda:g_{r,2}(\lambda)-g_{r,1}(\lambda)=2\}
			\longleftrightarrow
			\{(\gamma,r\Delta_k):f_r(\gamma)=1,\ k\ge1\}.
		}
		\]
	\end{theorem}
	
	\begin{proof}
		By Theorem \ref{thm:3.5}, it is enough to construct a bijection $\phi_4$
		from
		\[
		(\alpha,rJ_s),\qquad
		J_s=\Delta_{s+1}\setminus\{s\},\qquad
		rs,r(s+2)\notin\alpha,
		\]
		to the pairs in the statement.  Note that
		\(|J_s|=T_s+1\). For any $(\alpha,rJ_s)$,  first replace the largest part \(r(s+1)\) of \(rJ_s\) by \(rs+r\). This produces the staircase \(r\Delta_s\) and an additional part \(r\), which is reserved for the final partition \(\gamma\).

		Let \(\mu=\alpha\) and \(k=s\).  As long as \(\mu\) contains a part
		\(r\), remove one such part and proceed as follows:
		\begin{enumerate}
			\item If $k>1$ and a part $r(k-1)$ remains, replace
			\[
			r+r(k-1)\longmapsto rk,
			\]
			leaving \(k\) unchanged.
			\item Otherwise, replace
			\[
			r\longmapsto r(k+1)
			\]
			and decrease the staircase height from \(k\) to \(k-1\).
		\end{enumerate}
		When no part \(r\) remains, set
		\[
		{\gamma=\mu\cup(r),\qquad\beta=r\Delta_k.}
		\]
		The staircase remains nonempty. Indeed, if $s=1$, then
		$r\notin\alpha$. If the height decreases from $2$ to $1$,
		the part $r$ used in this step is necessarily the last
		remaining part $r$. So no further decrease is possible,
		and the final height satisfies $k\ge1$.

	For the inverse, remove the unique part $r$ from
	$\gamma$ and let $\mu$ be the remaining partition.
	At each height $k$, if $k>1$, replace each part
	$rk$ by
	\[
	rk\longmapsto r+r(k-1).
	\]
	If a part $r(k+2)$ remains, replace it by $r$,
	increase the staircase height to $k+1$, and repeat.
	Otherwise, stop. This yields a pair
	$(\mu,r\Delta_s)$ with
	\[
	rs,r(s+2)\notin\mu.
	\]
	Finally, merge the reserved part $r$ with the
	largest staircase part $rs$ to recover $rJ_s$.
	Thus the construction is reversible.

	Therefore, let $\phi_3$=$\phi_4$ $\circ$ $\phi_1$.
	\end{proof}
	\begin{example}
	 Let $\lambda=(5,4^2,3,2^3,1^3), r=2$, then \[
	  \phi_1(\lambda)=((5,3,1^3),2(4,2,1)),\qquad
	 \phi_3(\lambda)=((5,3,2,1^3),2(3,2,1)).
	 \]
	\end{example}
	\section{Consecutive $r$-Gap Sequences in Ordinary Partitions}
	\label{4}
	
	We now consider sequences of consecutive $r$-gaps. For $m\ge1$,
	we study partitions whose first $m$ $r$-gaps are consecutive.

	\begin{definition}
		For a partition \(\lambda\), let \(L_r(\lambda)\) denote the length of the maximal consecutive sequence of \(r\)-gaps beginning with \(g_{r,1}(\lambda)\). If this sequence is infinite, let \(L_r(\lambda)=\infty\).
	\end{definition}
	
	Equivalently,
	\[
	L_r(\lambda)\ge m
	\iff
	g_{r,j}(\lambda)=g_{r,1}(\lambda)+j-1
	\quad(1\le j\le m).
	\]
	By Lemma \ref{lem:decomposition}, $
	L_r(\lambda)=L_1(\nu),$
	where $L_1(\nu)$ is the ordinary mex-sequence length of  $\nu$.
	
\begin{definition}
	Let \(A_{r,m}(n)\) denote the number of partitions \(\lambda\) of \(n\) satisfying $
	L_r(\lambda)\ge m.$
		Equivalently, $
	A_{r,m}(n)
	=
	\#\{\lambda\vdash n:L_r(\lambda)\ge m\}.$
\end{definition}
	
	\subsection{Length at least \(m\)}
	
	\begin{theorem}\label{thm:atleast}
		For \(r,m\ge1\),
		\begin{equation}\label{eq:atleast}
			{
				\sum_{n\ge0}A_{r,m}(n)q^n
				=
				\frac{(q^{2r};q^{2r})_\infty}
				{(q;q)_\infty(q^{r(m+1)};q^{2r})_\infty}.
			}
		\end{equation}
	\end{theorem}
	
	\begin{proof}
		The remainder partition $\rho$ contributes \eqref{eq:remainderGF}.  By the
		Kaur--Rana--Eyyunni formula, the quotient partition $\nu$ contributes
		\[
		\frac{1}
		{(q^r;q^{2r})_\infty(q^{r(m+1)};q^{2r})_\infty}.
		\]
		Use
		\[
		(q^r;q^r)_\infty
		=
		(q^r;q^{2r})_\infty(q^{2r};q^{2r})_\infty.
		\]
	\end{proof}
	
	\begin{corollary}[Odd \(m\)]\label{cor:odd}
		If \(m\) is odd, then
		\begin{equation}\label{eq:odd}
			{
				\sum_{n\ge0}A_{r,m}(n)q^n
				=
				\frac{(q^{2r},q^{2r})_{\frac{m-1}{2}}}
				{(q;q)_\infty}.
			}
		\end{equation}
		Thus \(A_{r,m}(n)\) counts partitions in which
		\[
		2r,4r,\ldots,(m-1)r
		\]
		do not occur.
	\end{corollary}
	
	\begin{corollary}[Even \(m\)]\label{cor:even}
		If \(m\) is even, then
		\begin{equation}\label{eq:even}
		{
				\sum_{n\ge0}A_{r,m}(n)q^n
				=
				\frac{(q^{r},q^{2r})_{\frac{m}{2}}}
				{(q;q)_\infty}
				\sum_{k\ge0}q^{rT_k}.
			}
		\end{equation}
		Thus \(A_{r,m}(n)\) counts pairs \((\alpha,r\Delta_k)\) in which
		\[
		r,3r,\ldots,(m-1)r
		\]
		do not occur in \(\alpha\).
	\end{corollary}

	\begin{theorem}[Odd \(m\)]\label{thm:odd-bij}
		For odd \(m\), there is a weight-preserving bijection $\phi_5$
		\[
		\{\lambda:L_r(\lambda)\ge m\}
		\longleftrightarrow
		\{\mu:2r,4r,\ldots,(m-1)r\notin\mu\}.
		\]
	\end{theorem}
	
	\begin{proof}
	For any $\lambda$ which $L_r(\lambda)\ge m$ and $m$ be odd,	using the decomposition in Lemma \ref{lem:decomposition}, write $\lambda\longleftrightarrow(\rho,\nu)$
		and let $	\xi=G_r(\rho)$.
		Apply
		\[
		\Psi_m(\nu)=(\delta,\eta).
		\]
		For odd \(m\), all parts of \(\eta\) are even and at least \(m+1\).
		Apply Euler--Glaisher to the strict partition \(\delta\):
		\[
		\theta=G_2(\delta),
		\]
		so \(\theta\) has only odd parts.  Let
		\[
		\mu=\xi\cup r\theta\cup r\eta.
		\]
	The three classes consist, respectively, of parts not divisible by $r$,
	odd multiples of $r$, and even multiples of $r$.  The last  begins
		at \((m+1)r\), so none of the
		specified parts occur.
		
		Since the three classes are uniquely determined and each of the above
		maps is bijective, the construction is reversible.
	\end{proof}
	
	\begin{theorem}[Even \(m\)]\label{thm:even-bij}
		For even \(m\), there is a weight-preserving bijection $\phi_6$ \[
		\{\lambda:L_r(\lambda)\ge m\}
		\longleftrightarrow
	\left\{
	\mu=(\alpha,r\Delta_k):
	r,3r,\ldots,(m-1)r\notin\alpha
	\right\}.
		\]
	\end{theorem}
	
	\begin{proof}
		For any $\lambda$ which $L_r(\lambda)\ge m$ and $m$ be even,	again use the decomposition in Lemma \ref{lem:decomposition}, write \(\lambda\) to \((\rho,\nu)\), let \(\xi=G_r(\rho)\), and write
		\[
		\Psi_m(\nu)=(\delta,\eta).
		\]
		Now \(\eta\) has odd parts, all at least \(m+1\).  Apply
		Lemma \ref{lem:2.4}:
		\[
		\Gamma(\delta)=(2\chi,\Delta_k),
		\]
		where 2\(\chi\) has only even parts.  Let
		\[
		\alpha=\xi\cup 2r\chi\cup r\eta,
		\qquad
		\beta=r\Delta_k.
		\]
		
		The parts of $2r\chi$ are even multiples of $r$,
		while those of $r\eta$ are odd multiples of $r$
		and are at least $(m+1)r$.
		  The inverse separates the same three classes and reverses the
		maps.
	\end{proof}

	\begin{theorem}
		For $r,m\ge1$, the number $A_{r,m}(n)$ equals the
		number of partitions $\gamma\vdash n$ in which
		either all $r$-divisible parts are distinct, or
		there exists an integer $a\ge1$ such that
		\[
		f_{ra}(\gamma)\ge m+1,\qquad
		f_{rj}(\gamma)\le1\quad(j>a).
		\]
		Equivalently, the largest repeated $r$-divisible
		part, if it exists, occurs at least $m+1$ times.
	\end{theorem}
	
	\begin{proof}
		For any $\lambda$ which $L_r(\lambda)\ge m$,	by Lemma~\ref{lem:decomposition}, write
		$\lambda\leftrightarrow(\rho,\nu)$ and let
		\[
		\theta=\nu',\qquad
		\gamma=G_r(\rho)\cup r\theta.
		\]
		This is a weight-preserving bijection. Since
		\[
		f_j(\nu)=\theta_j-\theta_{j+1},
		\]
		the $r$-gaps of $\lambda$ correspond to the
		equalities $\theta_j=\theta_{j+1}$.
		
		If $\theta$ has distinct positive parts, then
		$L_r(\lambda)=\infty$. Otherwise, if its largest
		repeated positive part occurs $k$ times, then
		$L_r(\lambda)=k-1$.

	\end{proof}

	\subsection{Exact length}
	
\begin{definition}
	Let \(E_{r,m}(n)\) denote the number of partitions \(\lambda\) of \(n\) satisfying
	$
	L_r(\lambda)=m.$
	Equivalently, $
	E_{r,m}(n)
	=
	\#\{\lambda\vdash n:L_r(\lambda)=m\}.$
\end{definition}
	
	\begin{theorem}
		For all \(r,m\ge1\),
		\begin{equation}\label{eq:exact}
			{
				\sum_{n\ge0}E_{r,m}(n)q^n
				=
				\frac{1}{(q;q)_\infty}
				\sum_{s\ge1}
				q^{r(T_s+m)}(q^{rs};q^r)_m.
			}
		\end{equation}
	\end{theorem}
	
	\begin{proof}
	Let $s=g_{r,1}(\lambda).$
		In the quotient partition \(\nu\), exact length \(m\) means
		\[
		1,\ldots,s-1\in\nu,
		s,s+1,\ldots,s+m-1\notin\nu,
		s+m\in\nu.
		\]
		With \(Q=q^r\), the quotient partition \(\nu\) contribution is
		\[
		Q^{T_s+m}
		\frac{(Q^s;Q)_m}{(Q;Q)_\infty}.
		\]
		Multiplication by the remainder factor
		\[
		\frac{(Q;Q)_\infty}{(q;q)_\infty}
		\]
		and summation over \(s\) proves the result.
	\end{proof}
	
	For \(s\ge1\), define the gapped \(r\)-staircase
	\[
	B_{r,m,s}
	=
	r(s+m,s-1,s-2,\ldots,1).
	\]
	Its weight is
	\[
	|B_{r,m,s}|=r(T_s+m).
	\]
	
	\begin{theorem}
		There is a weight-preserving bijection $\phi_7$
		\[
		{
			\{\lambda:L_r(\lambda)=m\}
			\longleftrightarrow
			\bigcup_{s\ge1}
			\{(\alpha,B_{r,m,s}):
			rs,r(s+1),\ldots,r(s+m-1)\notin\alpha\}.
		}
		\]
	\end{theorem}
	
	\begin{proof}
	For any $\lambda$ which $L_r(\lambda)= m$ ,		using the decomposition in Lemma \ref{lem:decomposition}, write \(\lambda\) to \((\rho,\nu)\) and let \(s=g_{r,1}(\lambda)\).
		Remove from \(\nu\) one copy of every  part
		\[
		1,2,\ldots,s-1,s+m.
		\]
		The remainder \(\pi\) avoids
		\[
		s,s+1,\ldots,s+m-1.
		\]
		Let
		$\xi=G_r(\rho),
		\alpha=\xi\cup r\pi,
		\beta=B_{r,m,s}.$

	The construction is reversible.
	\end{proof}
	
	\begin{theorem}
		For all \(r,m\ge1\), the number \(E_{r,m}(n)\) equals the number of
		partitions \(\gamma\vdash n\) for which there is an integer \(a\ge1\) such that
		\[
	{
			f_{ra}(\gamma)=m+1,
			\qquad f_{rj}(\gamma)\le1\quad(j>a).
		}
		\]
		Equivalently, the largest \(r\)-divisible part occurring at least twice
		occurs exactly \(m+1\) times.
	\end{theorem}
	
	\begin{proof}[Analytic proof]
		Let \(C_{r,m}(n)\) enumerate the partitions in the theorem and put
		\(Q=q^r\).  Fix the largest repeated \(r\)-multiple as \(ra\).
		The nonmultiples of \(r\) are unrestricted, the smaller \(r\)-multiples
		are unrestricted, and the larger ones are distinct.  Hence
		\begin{align*}
			\sum_{n\ge0} C_{r,m}(n)q^n
			&=\frac{(Q;Q)_\infty}{(q;q)_\infty}
			\sum_{a\ge1}
			\frac{Q^{a(m+1)}(-Q^{a+1};Q)_\infty}{(Q;Q)_{a-1}}\\
			&=\frac{(Q^2;Q^2)_\infty}{(q;q)_\infty}
			\sum_{a\ge1}
			\frac{Q^{a(m+1)}(1-Q^a)}{(Q^2;Q^2)_a},
		\end{align*}
		where we used
		\[
		(-Q^{a+1};Q)_\infty
		=\frac{(-Q;Q)_\infty}{(-Q;Q)_a},
		\qquad
		(Q;Q)_{a-1}(-Q;Q)_a
		=\frac{(Q^2;Q^2)_a}{1-Q^a},
		\]
		and \((Q;Q)_\infty(-Q;Q)_\infty=(Q^2;Q^2)_\infty\).
		Consequently, the \(q\)-binomial theorem gives
		\begin{align*}
			\sum_{n\ge0} C_{r,m}(n)q^n
			&=\frac{(Q^2;Q^2)_\infty}{(q;q)_\infty}
			\left(
			\sum_{a\ge0}\frac{Q^{a(m+1)}}{(Q^2;Q^2)_a}
			-\sum_{a\ge0}\frac{Q^{a(m+2)}}{(Q^2;Q^2)_a}
			\right)\\
			&=\frac{(Q^2;Q^2)_\infty}{(q;q)_\infty}
			\left(
			\frac{1}{(Q^{m+1};Q^2)_\infty}
			-\frac{1}{(Q^{m+2};Q^2)_\infty}
			\right).
		\end{align*}
		On the other hand, since
		\(E_{r,m}(n)=A_{r,m}(n)-A_{r,m+1}(n)\),
		Theorem~\ref{thm:atleast} gives exactly the same generating function.
		Thus $\sum_{n\ge0} C_{r,m}(n)q^n=\sum_{n\ge0}E_{r,m}(n)q^n$.
	\end{proof}
	
	\begin{proof}[Combinatorial proof]
		Given \(\lambda\) with \(L_r(\lambda)=m\), use the decomposition in Lemma \ref{lem:decomposition}, write 
		\[
		\lambda\longleftrightarrow(\rho,\nu),
		\qquad
		f_j(\lambda)=f_j(\rho)+rf_j(\nu),
		\quad 0\le f_j(\rho)<r.
		\]
		Let \(s=\mex(\nu)\).  Exact length \(m\) means
		\[
		f_j(\nu)>0\ (1\le j<s),\qquad
		f_j(\nu)=0\ (s\le j<s+m),\qquad
		f_{s+m}(\nu)>0.
		\]
		Set \(\theta=\nu'\).  Since
		\(f_j(\nu)=\theta_j-\theta_{j+1}\), with trailing zero parts
		understood, these conditions become
		\[
		\theta_1>\cdots>\theta_s
		=\theta_{s+1}=\cdots=\theta_{s+m}
		>\theta_{s+m+1}.
		\]
		Thus \(a=\theta_s\) is the largest repeated part of \(\theta\),
		and it occurs exactly \(m+1\) times.  Let
		\[
	{
			\gamma=G_r(\rho)\cup r\theta.
		}
		\]
		The partition \(G_r(\rho)\) has no \(r\)-divisible parts, so \(ra\)
		is the largest repeated \(r\)-multiple in \(\gamma\), occurring
		exactly \(m+1\) times.  The map preserves weight since
		\[
		|\gamma|=|\rho|+r|\theta|=|\rho|+r|\nu|=|\lambda|.
		\]
		
		Conversely, split a partition \(\gamma\) of the stated type uniquely as
		\(\gamma=\xi\cup r\theta\), where \(\xi\) has no parts divisible
		by \(r\).  The largest repeated part of \(\theta\) occurs exactly
		\(m+1\) times, so for \(\nu=\theta'\) the first consecutive block
		of missing parts has length exactly \(m\).  Recover
		\(\rho=G_r^{-1}(\xi)\) and then \(\lambda\) from
		\(f_j(\lambda)=f_j(\rho)+rf_j(\nu)\).
		All steps are reversible, proving the bijection.
	\end{proof}
	\begin{example}
		Let $\lambda=(6^2,5,4,3,2^2,1^3),r=2,m=3$, then $\rho=(5,4,3,1), \nu=(6,2,1).$ From above, $\theta=(3,2,1^4)$, so $\gamma=(6,5,4,3,2^4,1^5)$.
	\end{example}

	\section{The first two total-multiplicity \(r\)-gaps and gap sequences in overpartitions}
	\label{5}

	In this section, we extend our study to overpartitions,
	where $r$-gaps are defined in terms of total multiplicities.
	We investigate the sums of the first two $r$-gaps,
	their difference, and prescribed differences between
	the two gaps. We also study consecutive $r$-gap
	sequences of length at least $m$ and exactly $m$,
	providing generating functions and combinatorial
	interpretations.

	An overpartition is a partition in which the first occurrence of each
	part size may be overlined \cite{5}.  For an overpartition \(\overline\lambda\), let $
	M_j(\overline\lambda)
	=
	\#\{\text{occurrences of }j\text{ in }\overline\lambda,
	\text{ overlined or not}\}.$
	
\begin{definition}
	Let \(\overline\lambda\) be an overpartition and \(r\ge1\). A positive integer \(j\) is a \emph{total-multiplicity \(r\)-gap} of \(\overline\lambda\) if $
	M_j(\overline\lambda)<r.$
	We write the total-multiplicity \(r\)-gaps of \(\overline\lambda\) in increasing order as
	\[
	g_{r,1}^{\Tot}(\overline\lambda)
	<
	g_{r,2}^{\Tot}(\overline\lambda)
	<\cdots.
	\]
\end{definition}
	
	\begin{definition}
		Let \(L_r^{\Tot}(\overline\lambda)\) denote the length of the longest
		consecutive sequence of total-multiplicity \(r\)-gaps beginning with
		\(g_{r,1}^{\Tot}(\overline\lambda)\). If this sequence is infinite, let $
		L_r^{\Tot}(\overline\lambda)=\infty.$
	\end{definition}

	For a fixed part size $j$, let $x=q^j$.
	There is one choice for multiplicity zero and two
	for each positive multiplicity, depending on whether
	the first occurrence is overlined. Thus,
	
	\begin{align*}
		U(x)&=1+2x+2x^2+\cdots=\frac{1+x}{1-x},\\
		L_r(x)&=1+2x+\cdots+2x^{r-1}
		=\frac{1+x-2x^r}{1-x},\\
		H_r(x)&=2x^r+2x^{r+1}+\cdots=\frac{2x^r}{1-x},
	\end{align*}
	where the three factors describe unrestricted multiplicity,
	multiplicity less than \(r\), and multiplicity at least \(r\),
	respectively.  We use these local factors throughout this section.
	
	\subsection{Sums of the first two $r$-gaps over overpartitions}

We first consider the sum of the least $r$-gap and the second least $r$-gap.
Define $
\overline{\sigma}_{1,r}(n)
=\sum_{\lambda\vdash n}g_{r,1}^{\mathrm{tot}}(\lambda).$ and  $
\overline\sigma_{2,r}(n)
=\sum_{\overline\lambda\vdash n}
g_{r,2}^{\Tot}(\overline\lambda).$

\begin{theorem}
	For every $r\ge1$,
	\[
	\sum_{n\ge0}\overline{\sigma}_{1,r}(n)q^n
	=\frac{(-q;q)_\infty}{(q;q)_\infty}
	\sum_{k\ge0}\frac{2^kq^{rT_k}}{(-q;q)_k}.
	\]
	
\end{theorem}

\begin{proof}
	Since $
	g_{r,1}^{\mathrm{tot}}(\lambda)
	=\#\{k\ge0:g_{r,1}^{\mathrm{tot}}(\lambda)>k\},$
	we count overpartitions in which every part size
	$1,\ldots,k$ occurs at least $r$ times.
	Hence
	\[
	\begin{aligned}
		\sum_{n\ge0}\overline{\sigma}_{1,r}(n)q^n
		&=\sum_{k\ge0}
		\left(\prod_{j=1}^{k}H_r(q^j)\right)
		\left(\prod_{j>k}U(q^j)\right)\\
		&=\frac{1}{(q;q)_\infty}
		\sum_{k\ge0}2^kq^{rT_k}
		(-q^{k+1};q)_\infty\\
		&=\frac{(-q;q)_\infty}{(q;q)_\infty}
		\sum_{k\ge0}
		\frac{2^kq^{rT_k}}{(-q;q)_k}.
	\end{aligned}
	\]
\end{proof}

	Define $
	\overline\sigma_{2,r}(n)
	=\sum_{\overline\lambda\vdash n}
	g_{r,2}^{\Tot}(\overline\lambda).$
	
	\begin{theorem}
		For every \(r\ge1\),
		\begin{equation}\label{eq:over-second-sum}
			{\begin{aligned}
					\sum_{n\ge0}\overline\sigma_{2,r}(n)q^n
					={}&\frac{1}{(q;q)_\infty}
					\sum_{k\ge2} k\,2^{k-2}
					(1+q^k-2q^{rk})(-q^{k+1};q)_\infty\\
					&\quad\times\sum_{s=1}^{k-1}
					q^{r(T_{k-1}-s)}(1+q^s-2q^{rs}).
			\end{aligned}}
		\end{equation}
	\end{theorem}
	
	\begin{proof}
	Suppose the first two total-multiplicity \(r\)-gaps are
		\[
		g_{r,1}^{\Tot}(\overline\lambda)=s,
		\qquad g_{r,2}^{\Tot}(\overline\lambda)=k,
		\qquad 1\le s<k.
		\]
		The multiplicities at \(s\) and \(k\) are less than \(r\), those at
		all other sizes less than \(k\) are at least \(r\), and those greater than \(k\)
		are unrestricted.  The generating function for this class is 
		\[
		\begin{aligned}
			F_{r;s,k}(q)
			&=L_r(q^s)L_r(q^k)
			\prod_{\substack{1\le j<k\\j\ne s}}H_r(q^j)
			\prod_{j>k}U(q^j)\\
			&=\frac{2^{k-2}q^{r(T_{k-1}-s)}}{(q;q)_\infty}
			(1+q^s-2q^{rs})(1+q^k-2q^{rk})
			(-q^{k+1};q)_\infty.
		\end{aligned}
		\]
		Every overpartition in this class contributes \(k\) to
		\(\overline\sigma_{2,r}(n)\).  Multiplying by \(k\) and summing over
		\(1\le s<k\) gives \eqref{eq:over-second-sum}.
	\end{proof}

	We next consider the difference between the sums
	of the first and second total-multiplicity $r$-gaps
	and give a combinatorial interpretation.
	
	\begin{theorem}
		For $r\ge1$, let $
		\overline D_r(n)
		=\overline\sigma_{2,r}(n)
		-\overline\sigma_{1,r}(n).$
		Then
		\[
		\begin{aligned}
			\sum_{n\ge0}\overline D_r(n)q^n
			={}&\frac{1}{(q;q)_\infty}
			\sum_{k\ge1}2^{k-1}(-q^{k+1};q)_\infty\\
			&\times\sum_{s=1}^{k}
			q^{r(T_k-s)}(1+q^s-2q^{rs}).
		\end{aligned}
		\]
		Moreover, $\overline D_r(n)$ counts pairs
		$(\mu,\beta)$ of overpartitions, where
		\[
		\beta=\bigcup_{\substack{1\le j\le k\\j\ne s}}C_j,
		\qquad
		C_j\in\{(j^r),(\overline j,j^{r-1})\},
		\]
		for some $1\le s\le k$, and $\mu$ satisfies
		\[
		M_s(\mu)<r,\qquad
		\overline j\notin\mu
		\quad(1\le j\le k,\ j\ne s),
		\]
		with $|\mu|+|\beta|=n$.
	\end{theorem}
	
	\begin{proof}[Analytic proof]
		For each overpartition $\lambda$, we have
		\[
		g_{r,2}^{\mathrm{tot}}(\lambda)
		-g_{r,1}^{\mathrm{tot}}(\lambda)
		=\#\{k:g_{r,1}^{\mathrm{tot}}(\lambda)
		\le k<g_{r,2}^{\mathrm{tot}}(\lambda)\}.
		\]
		Fix such a $k$ and let
		$s=g_{r,1}^{\mathrm{tot}}(\lambda)$.
		Then
		\[
		M_s(\lambda)<r,\qquad
		M_j(\lambda)\ge r
		\quad(1\le j\le k,\ j\ne s).
		\]
		Hence
		\[
		\begin{aligned}
			&\sum_{n\ge0}\overline D_r(n)q^n\\
			&=\sum_{k\ge1}\sum_{s=1}^{k}
			L_r(q^s)
			\prod_{\substack{1\le j\le k\\j\ne s}}
			H_r(q^j)
			\prod_{j>k}U(q^j)\\
			&=\frac{1}{(q;q)_\infty}
			\sum_{k\ge1}2^{k-1}(-q^{k+1};q)_\infty
			\sum_{s=1}^{k}
			q^{r(T_k-s)}(1+q^s-2q^{rs}).
		\end{aligned}
		\]
	\end{proof}
	
	\begin{proof}[Combinatorial  proof]
		Consider pairs $(\lambda,k)$ satisfying $
		g_{r,1}^{\mathrm{tot}}(\lambda)
		\le k<g_{r,2}^{\mathrm{tot}}(\lambda).$
		They are counted by $\overline D_r(n)$.
		Let $s=g_{r,1}^{\mathrm{tot}}(\lambda)$.
		Then every part size $j\le k$, except $s$,
		occurs at least $r$ times.
		
		For each such $j$, remove $r$ copies of $j$,
		including the overlined copy if it exists. The removed parts form an overpartition $\beta$,
		with a block $(j^r)$ or $(\overline j,j^{r-1})$
		for each such $j$,
		and let $\mu$ be the remaining overpartition.	Then $M_s(\mu)<r$, and no overlined part
		of size $j\le k$, $j\ne s$, remains in $\mu$.
		Moreover, $
		|\mu|+|\beta|=|\lambda|=n.$

		Conversely, the part sizes of $\beta$ uniquely
		determine $k$ and $s$. Adjoining $\beta$ to
		$\mu$ then recovers the marked pair $(\lambda,k)$.
		Hence the construction is a weight-preserving bijection.
		
	\end{proof}

	\subsection{A fixed difference between the first two \(r\)-gaps}
	
	For \(t\ge1\), define
	\[
	\overline\Delta_{r,t}(n)
	=\#\{\overline\lambda\vdash n:
	g_{r,2}^{\Tot}(\overline\lambda)
	-g_{r,1}^{\Tot}(\overline\lambda)=t\}.
	\]
	
	\begin{theorem}
		For \(r,t\ge1\),
		\begin{equation}\label{eq:over-fixed-difference}
	{\begin{aligned}
					\sum_{n\ge0}\overline\Delta_{r,t}(n)q^n
					={}&\frac{1}{(q;q)_\infty}
					\sum_{s\ge1}2^{s+t-2}q^{r(T_{s+t-1}-s)}\\
					&\quad\times(1+q^s-2q^{rs})
					(1+q^{s+t}-2q^{r(s+t)})\\
					&\quad\times(-q^{s+t+1};q)_\infty.
			\end{aligned}}
		\end{equation}
	\end{theorem}
	
	\begin{proof}
	Let	$g_{r,1}^{\Tot}(\overline\lambda)=s,
		 g_{r,2}^{\Tot}(\overline\lambda)=s+t.$ The $s+t-2$ forced part sizes are
		$1,\ldots,s+t-1$, excluding $s$,
		 whose multiplicities are at
		least \(r\).  The sizes \(s\) and \(s+t\) have multiplicities less
		than \(r\), and all larger sizes are unrestricted.  Hence the
		fixed-\(s\) generating function is
		\[
		L_r(q^s)L_r(q^{s+t})
		\prod_{\substack{1\le j<s+t\\j\ne s}}H_r(q^j)
		\prod_{j>s+t}U(q^j).
		\]
		Using
		\(\sum_{1\le j<s+t,\,j\ne s}j=T_{s+t-1}-s\)
		and substituting the local factors yields
		\eqref{eq:over-fixed-difference}.
	\end{proof}

	Recall from Section~\ref{3} that $
	K_{s,t}=\Delta_{s+t-1}\setminus\{s\}.$
	For each \(j\) in the set
	\[
	I_{s,t}=\{1,2,\ldots,s+t-1\}\setminus\{s\},
	\]
	define two overpartition blocks $
	B_j^{(0)}=(j^r),
	B_j^{(1)}=(\overline j,j^{r-1}).$

A \emph{binary-decorated one-gap $r$-staircase}
$D_{r;s,t}$ is formed by choosing one of the two
blocks $B_j^{(0)}$ and $B_j^{(1)}$ for each
$j\in I_{s,t}$. There are $2^{s+t-2}$ such
staircases, each of weight
\[
|D_{r;s,t}|=r(T_{s+t-1}-s).
\]

	\begin{theorem}
		\label{thm:over-one-gap-bij}
		For every \(r,t\ge1\), overpartitions with
		\(g_{r,2}^{\Tot}-g_{r,1}^{\Tot}=t\) are in weight-preserving
		bijection with pairs \((\mu,D_{r;s,t})\), where \(s\ge1\),
		\(D_{r;s,t}\) is as above, and \(\mu\) is an overpartition satisfying
		\begin{enumerate}
			\item at every \(j\in I_{s,t}\), only non-overlined copies of \(j\)
			are allowed;
			\item \(M_s(\mu)<r\) and \(M_{s+t}(\mu)<r\);
			\item for \(j>s+t\), both kinds of occurrences are unrestricted.
		\end{enumerate}
	\end{theorem}
	
	\begin{proof}
		Given \(\overline\lambda\) with
		\(g_{r,2}^{\Tot}-g_{r,1}^{\Tot}=t\), let
		\(s=g_{r,1}^{\Tot}(\overline\lambda)\).  Every size
		\(j\in I_{s,t}\) occurs at least \(r\) times.  If \(\overline j\) occurs remove
		\(B_j^{(1)}\), and otherwise if \(\overline j\) does not occur remove
		\(B_j^{(0)}\).  These removed parts form
		\(D_{r;s,t}\).  Denote the remainder by \(\mu\). 
		At the forced part sizes, only non-overlined copies
		remain; the total multiplicities at $s$ and $s+t$
		are less than $r$, and all larger parts are unchanged.

		Conversely, the part sizes of $D_{r;s,t}$ uniquely
		determine $s$, while its overlined parts record
		the overlining choices. Adding its parts back
		to $\mu$ uniquely recovers $\overline\lambda$.
		Thus the construction is a weight-preserving bijection.
		
	\end{proof}
	
	
	\subsection{Length at least \(m\)}
	
\begin{definition}
	Let \(\overline A^{\Tot}_{r,m}(n)\) denote the number of overpartitions of \(n\) whose total-multiplicity \(r\)-gap sequence has length at least \(m\). Thus,
	\[
	\overline A^{\Tot}_{r,m}(n)
	=
	\#\{\overline\lambda\vdash n:
	L_r^{\Tot}(\overline\lambda)\ge m\}.
	\]
\end{definition}

	\begin{theorem}\label{thm:over-atleast}
		\begin{align}
			\sum_{n\ge0}\overline A^{\Tot}_{r,m}(n)q^n
			&=
			\sum_{s\ge1}
			\left(\prod_{j=1}^{s-1}\frac{2q^{rj}}{1-q^j}\right)
			\left(\prod_{j=s}^{s+m-1}
			\frac{1+q^j-2q^{rj}}{1-q^j}\right)
			\left(\prod_{j=s+m}^{\infty}\frac{1+q^j}{1-q^j}\right)
			\label{eq:over-atleast-a}
			\\
			&=
			{
				\frac{1}{(q;q)_\infty}
				\sum_{s\ge1}
				2^{s-1}q^{r\binom{s}{2}}
				(-q^{s+m};q)_\infty
				\prod_{i=0}^{m-1}
				(1+q^{s+i}-2q^{r(s+i)}).
			}
			\label{eq:over-atleast-b}
		\end{align}
	\end{theorem}
	
	\begin{proof}
		Let $s=g_{r,1}^{\Tot}(\overline\lambda).$
		Then $M_j\ge r\quad(1\le j<s),M_j<r\quad(s\le j\le s+m-1),$
		and all larger sizes are unrestricted.  Multiply the corresponding local
		factors \(H_r,L_r,U\) and sum over \(s\).
	\end{proof}
	
	For \(1\le j<s\), define
	\[
	B_j^{(0)}=(j^r),
	\qquad
	B_j^{(1)}=(\overline j,j^{r-1}).
	\]
	A binary-decorated \(r\)-staircase of height \(s-1\) is
	\[
	D=
	B_1^{(\varepsilon_1)}
	\cup\cdots\cup
	B_{s-1}^{(\varepsilon_{s-1})},
	\qquad
	\varepsilon_i\in\{0,1\}.
	\]
	There are \(2^{s-1}\) choices and
	\[
	|D|=r\binom{s}{2}.
	\]
	
	\begin{theorem}
		There is a weight-preserving bijection between the overpartitions
		$\overline\lambda$ satisfying
		\[
		L_r^{\Tot}(\overline\lambda)\ge m
		\]
		and pairs $(D,\mu)$, where $D$ is a binary-decorated
		$r$-staircase of height $s-1$ for some $s\ge1$, and $\mu$
		satisfies the following conditions:
		\begin{enumerate}
			\item for \(j<s\), only non-overlined copies of \(j\) remain;
			\item for \(s\le j\le s+m-1\), the total multiplicity is \(<r\);
			\item for \(j\ge s+m\), there is no restriction.
		\end{enumerate}
	\end{theorem}
	
	\begin{proof}
For any $\overline{\lambda}$ satisfying $L_r^{\Tot}(\overline\lambda)\ge m$, for every \(j<s\), the total multiplicity is at least \(r\).  If
		\(\overline j\) is not a part of $\overline{\lambda}$, remove \(B_j^{(0)}\); if it is a part of $\overline{\lambda}$, remove
		\(B_j^{(1)}\).  The removed parts form \(D\).  The remaining small
		copies are non-overlined,
		the parts of sizes $s,\ldots,s+m-1$ have
		total multiplicity less than $r$
		, and larger sizes are unchanged.

	\end{proof}
	
	We next give a different interpretation in terms of the largest repeated
	part of an overpartition.  Here ``repeated'' refers to total multiplicity,
	regardless of overlining.  Let $\overline\theta$ be an overpartition, and let
	$\theta=(\theta_1,\theta_2,\ldots)$ be the ordinary partition
	obtained by removing all overlines. We set $\theta_j=0$ for
	$j$ larger than the length of $\theta$.  Let \(\mathcal C_r(n)\) be the set of
	pairs \((\overline\rho,\overline\theta)\) satisfying
	\begin{equation}\label{eq:conjugate-over-pairs}
		|\overline\rho|+r|\overline\theta|=n,
		\qquad M_j(\overline\rho)<r\quad(j\ge1),
		\qquad
		\overline j\in\overline\rho
		\ \Longrightarrow\ \theta_j=\theta_{j+1}.
	\end{equation}

	\begin{theorem} \label{thm:5.9}
		For \(r,m\ge1\), the number
		\(\overline A^{\Tot}_{r,m}(n)\) is equal to the number of pairs
		\((\overline\rho,\overline\theta)\in\mathcal C_r(n)\)
	for which the underlying partition \(\theta\) either has distinct positive parts or has a largest repeated positive part occurring at least \(m+1\) times.
	\end{theorem}

For the analytic proof, let
$(\bar\rho,\bar\theta)\in\mathcal C_r(n)$,
and  $\theta=(\theta_1,\theta_2,\ldots)$
denote the underlying partition of $\bar\theta$.
let
\[
a_j=\theta_j-\theta_{j+1},
\qquad
b_j=M_j(\bar\rho),\qquad 0\le b_j<r.
\]

	\begin{proof}[Analytic proof]
		
		If $a_j=0$, an overline may occur in $\bar\rho$
		when $b_j>0$, giving the local generating function
		\[
		1+2\sum_{b=1}^{r-1}q^{jb}=L_r(q^j).
		\]
		If $a_j>0$, the part $\theta_j$ may be overlined
		in $\bar\theta$, whereas all copies of $j$ in
		$\bar\rho$ are non-overlined. This contributes
		\[
		2\sum_{a\ge1}\sum_{b=0}^{r-1}q^{j(ra+b)}
		=\frac{2q^{rj}}{1-q^j}=H_r(q^j).
		\]
		Thus unrestricted $a_j$ contributes
		$L_r(q^j)+H_r(q^j)=U(q^j)$.
		
		Let $s$ be the least positive integer with $a_s=0$.
		The condition on $\theta$ is equivalent to
		\[
		a_j>0\quad(1\le j<s),\qquad
		a_j=0\quad(s\le j<s+m).
		\]
		Hence the generating function for the stated pairs is
		\[
		\begin{aligned}
			&\sum_{s\ge1}
			\left(\prod_{j=1}^{s-1}H_r(q^j)\right)
			\left(\prod_{j=s}^{s+m-1}L_r(q^j)\right)
			\left(\prod_{j\ge s+m}U(q^j)\right)\\
			&=\frac{1}{(q;q)_\infty}
			\sum_{s\ge1}
			2^{s-1}q^{r\binom{s}{2}}
			(-q^{s+m};q)_\infty
			\prod_{i=0}^{m-1}
			(1+q^{s+i}-2q^{r(s+i)})\\
			&=\sum_{n\ge0}A_{r,m}^{\mathrm{tot}}(n)q^n.
		\end{aligned}
		\]
	\end{proof}

	\begin{proof}[Combinatorial proof]
		Given an overpartition \(\overline\lambda\) whose total-multiplicity
		$r$-gap sequence has length at least $m$, write $
		M_j(\overline\lambda)=r a_j+b_j,
		 0\le b_j<r,$
		and let \(\nu\) be the ordinary partition with \(a_j\) copies of
		\(j\).  Let \(\theta=\nu'\), and let \(\rho\) have \(b_j\) copies of
		\(j\).  If \(\overline j\) occurs in \(\overline\lambda\), transfer
		its overline to \(\rho\) when \(a_j=0\), and otherwise  when \(a_j\neq0\) overline the
		part of size \(\theta_j\) in \(\theta\).  This is well-defined, since \(a_j=\theta_j-\theta_{j+1}>0\) ensures that distinct such indices \(j\) correspond to distinct part sizes of \(\theta\).  Denote the resulting
		overpartitions by \(\overline\rho\) and \(\overline\theta\).
		Then \eqref{eq:conjugate-over-pairs} holds, and
		\[
		|\overline\lambda|=|\overline\rho|+r|\overline\theta|.
		\]
		
		Moreover,
		\[
		M_j(\overline\lambda)<r
		\Longleftrightarrow a_j=0
		\Longleftrightarrow \theta_j=\theta_{j+1}.
	\]
		Thus consecutive total-multiplicity $r$-gaps correspond to consecutive equalities among the parts of $\theta$. If the largest repeated positive part of $\theta$ occurs $k$ times, the first consecutive $r$-gap sequence has length $k-1$. If $\theta$ has distinct positive parts, this sequence is infinite. 
		
		Conversely, recover \(a_j=\theta_j-\theta_{j+1}\) and
		\(b_j=M_j(\overline\rho)\).  Recover the overline at size \(j\)
		from \(\overline\rho\) if \(a_j=0\); if \(a_j>0\), recover it
		from whether the part size \(\theta_j\) is overlined in
		\(\overline\theta\).  The restriction in
		\eqref{eq:conjugate-over-pairs} makes the two cases disjoint.
		Reconstruct \(\overline\lambda\) with total multiplicity
		\(r a_j+b_j\).  Thus the construction is a weight-preserving bijection
		between all overpartitions and \(\mathcal C_r(n)\).
		
	\end{proof}
	
	\subsection{Exact length}
	
\begin{definition}
	Let \(\overline E^{\Tot}_{r,m}(n)\) denote the number of overpartitions of \(n\) whose total-multiplicity \(r\)-gap sequence has length exactly \(m\). Thus,
	\[
	\overline E^{\Tot}_{r,m}(n)
	=
	\#\{\overline\lambda\vdash n:
	L_r^{\Tot}(\overline\lambda)=m\}.
	\]
\end{definition}
	
	\begin{theorem}\label{thm:over-exact}
		\begin{align}
			\sum_{n\ge0}\overline E^{\Tot}_{r,m}(n)q^n
			=
		{
				\frac{1}{(q;q)_\infty}
				\sum_{s\ge1}
				2^s q^{r(\binom{s+1}{2}+m)}
				(-q^{s+m+1};q)_\infty
				\prod_{i=0}^{m-1}
				(1+q^{s+i}-2q^{r(s+i)}).
			}
			\label{eq:over-exact}
		\end{align}
	\end{theorem}
	
	\begin{proof}
		Let $s=g_{r,1}^{\Tot}(\overline\lambda),$ exact length means
		$M_j\ge r\quad(1\le j<s)$,
		$M_j<r\quad(s\le j\le s+m-1)$,
		and
		$M_{s+m}\ge r$.
		Thus the fixed-\(s\) factor is
		\[
		\prod_{j=1}^{s-1}H_r(q^j)
		\prod_{j=s}^{s+m-1}L_r(q^j)
		H_r(q^{s+m})
		\prod_{j=s+m+1}^{\infty}U(q^j).
		\]
		Substitution of the local factors yields \eqref{eq:over-exact}.
	\end{proof}
	
A binary-decorated gapped $r$-staircase consists of the blocks
$B_j^{(\varepsilon_j)}$ for
$j\in\{1,\ldots,s-1,s+m\}$, where
$\varepsilon_j\in\{0,1\}$.
	Thus it has \(2^s\) decorations and weight
	\[
	r\left(\binom{s+1}{2}+m\right).
	\]
	
	\begin{theorem}
		There is a weight-preserving bijection between the overpartitions
		$\overline\lambda$ satisfying
		\[
		L_r^{\Tot}(\overline\lambda)=m
		\]
		and pairs $(C,\mu)$, where $C$ consists of one decorated
		$r$-block at each of the levels
		\[
		1,\ldots,s-1,s+m,
		\]
		and $\mu$ satisfies the following conditions:
		\begin{enumerate}
			\item for \(j<s\), only non-overlined copies remain;
			\item for \(s\le j\le s+m-1\), the total multiplicity is \(<r\);
			\item at \(j=s+m\), only non-overlined copies remain;
			\item for \(j>s+m\), there is no restriction.
		\end{enumerate}
	\end{theorem}
	
	\begin{proof}
For any $\overline{\lambda}$ satisfying $	L_r^{\Tot}(\overline\lambda)=m$, for every size \(j\in\{1,\ldots,s-1,s+m\}\), remove
		\(B_j^{(0)}\) when \(\overline j\) is not a part of $\overline{\lambda}$ and \(B_j^{(1)}\) when it is
		a part of $\overline{\lambda}$.  The removed parts form \(C\).  The remaining parts are
		exactly those listed above.  
	\end{proof}
	
	\begin{theorem}
		For \(r,m\ge1\), the number
		\(\overline E^{\Tot}_{r,m}(n)\) equals the number of pairs
		\((\overline\rho,\overline\theta)\in\mathcal C_r(n)\)
		for which the largest repeated positive part of $\overline{\theta}$ occurs
		\emph{exactly} \(m+1\) times, counting both overlined and
		non-overlined occurrences.
	\end{theorem}
	
		
		\begin{proof}[Analytic proof]
			Let $(\bar\rho,\bar\theta)\in\mathcal C_r(n)$,
			and let $\theta=(\theta_1,\theta_2,\ldots)$ be
			the underlying partition of $\bar\theta$. Put
			$a_j=\theta_j-\theta_{j+1}$.
			As in the analytic proof of Theorem~\ref{thm:5.9},
			the local generating functions for $a_j=0$,
			$a_j>0$, and unrestricted $a_j$ are
			$L_r(q^j)$, $H_r(q^j)$, and $U(q^j)$,
			respectively.
			
			The largest repeated positive part of $\theta$
			occurs exactly $m+1$ times if and only if,
			for some $s\ge1$,
			\[
			a_j>0\ (1\le j<s),\qquad
			a_s=\cdots=a_{s+m-1}=0,\qquad
			a_{s+m}>0.
			\]
			Hence the generating function for the stated pairs is
			\[
			\begin{aligned}
				&\sum_{s\ge1}
				\left(\prod_{j=1}^{s-1}H_r(q^j)\right)
				\left(\prod_{j=s}^{s+m-1}L_r(q^j)\right)
				H_r(q^{s+m})
				\left(\prod_{j\ge s+m+1}U(q^j)\right)\\
				&=\frac{1}{(q;q)_\infty}
				\sum_{s\ge1}
				2^s q^{r\left(\binom{s+1}{2}+m\right)}
				(-q^{s+m+1};q)_\infty
				\prod_{i=0}^{m-1}
				(1+q^{s+i}-2q^{r(s+i)})\\
				&=\sum_{n\ge0}E_{r,m}^{\mathrm{tot}}(n)q^n.
			\end{aligned}
			\]
		\end{proof}

		\begin{proof}[Combinatorial proof]
			We use the weight-preserving bijection $
			\overline\lambda
			\longleftrightarrow
			(\overline\rho,\overline\theta)\in\mathcal C_r(n)$
			constructed in the proof of Theorem~\ref{thm:5.9}.
			Write $
			M_j(\overline\lambda)=ra_j+b_j,
		 0\le b_j<r,$
			and let $\theta$ denote the underlying partition
			of $\overline\theta$. By construction, $
			a_j=\theta_j-\theta_{j+1}.$
			
			Let $s=g_{r,1}^{\Tot}(\overline\lambda)$.
			Then $L_r^{\Tot}(\overline\lambda)=m$ if and only if
			\[
			a_j>0 \quad (1\le j<s),\qquad
			a_s=\cdots=a_{s+m-1}=0,\qquad
			a_{s+m}>0.
			\]
			In terms of $\theta$, these conditions become
			\[
			\theta_1>\cdots>\theta_s
			=\theta_{s+1}=\cdots=\theta_{s+m}
			>\theta_{s+m+1}.
			\]
			Thus $\theta_s$ is the largest repeated positive
			part of $\theta$, occurring exactly $m+1$ times.
			Conversely, if the largest repeated positive part
			of $\theta$ occurs exactly $m+1$ times, the same
			inequalities hold for some $s$, yielding
			$L_r^{\Tot}(\overline\lambda)=m$.
			The result follows from the bijection.
		\end{proof}
		
		\begin{example}
			Let $\lambda=(\overline{1},1^2,\overline{2},2,3,4,5,6^2), r=2,m=3.$ Then $\overline{\rho}=(5,4,3,1)$, $\overline{\theta}=(\overline{3},\overline{2},1^4)$.
		\end{example}

	
	\begin{remark}
		Aricheta and Donato \cite{2} studied the least \(r\)-gap of an overpartition using only the multiplicities of the non-overlined parts. The same convention may be applied to successive \(r\)-gaps. In this case, the overlined parts form an independent distinct partition, contributing the factor
		$(-q;q)_\infty$,
		while the \(r\)-gap statistics are determined entirely by the non-overlined parts. Hence the corresponding analogues of the results in Sections~\ref{3} and~\ref{4} follow directly from the ordinary partition case. The total-multiplicity convention considered here, however, leads to different local factors and combinatorial structures.
	\end{remark}
	
	\section*{Funding Declaration}
	 This work is supported by National Key Research and Development Program of China
	(2023YFA\allowbreak1009401).

	\section*{Declarations}
	\noindent\textbf{Ethics declaration:} Not applicable.
	
	\noindent\textbf{Ethics, Consent to Participate, and Consent to Publish declarations:}
	Not applicable.
	
	\noindent\textbf{Competing Interest declaration:}
	The authors declare that there are no competing interests.

	
	
	

\end{document}